\documentclass[12pt]{article}
\usepackage[utf8]{inputenc}
\usepackage{cite}
\usepackage{graphicx}
\usepackage{amsmath}
\usepackage{amsthm}
 \usepackage{amssymb}
 \usepackage{geometry}
 \usepackage[nottoc]{tocbibind}
 \usepackage{listings}
\usepackage{pdfpages}
\usepackage{mathtools}
\usepackage{hyperref}
\theoremstyle{definition}
\newtheorem{definition}{Definition}[section]
\newtheorem{theorem}{Theorem}[section]

\newtheorem{claim}{Claim}[section]

\newtheorem{lemma}[theorem]{Lemma}
\theoremstyle{remark}

\usepackage{pdfpages}
\usepackage{hyperref}

\DeclareMathOperator*{\argmin}{argmin}

\title{Unconditionally Stable, Second Order in Time\\ Threshold Dynamics in Three Dimensions}

\date{December 2026}
\author{Jiajia Guo\thanks{Department of Mathematical Sciences, Carnegie Mellon University, Pittsburgh, PA 15213, USA (\href{mailto:jiajiag@andrew.cmu.edu}{Email: jiajiag@andrew.cmu.edu})} and Selim Esedoglu\thanks{Department of Mathematics, University of Michigan, Ann Arbor, MI 48109, USA (\href{mailto:esedoglu@umich.edu}{Email: esedoglu@umich.edu})}}
\begin{document}

\maketitle
\begin{abstract}
\noindent 
We exhibit a new, two-step threshold dynamics scheme for motion by mean curvature of a set in three dimensions that is second order consistent in time and unconditionally gradient stable: 
A nonlocal approximation to the perimeter of the set, identified in \cite{esedoglu_otto} as a Lyapunov function for the original (and only first order) Merriman-Bence-Osher (MBO) algorithm \cite{mbo92}, is shown to be bounded in time for the new scheme regardless of the time step size.
Convergence of the scheme and its second order accuracy in time is verified via numerical convergence studies.
\end{abstract}

\section{Introduction}
\label{sec:introduction}
Mean curvature flow of an interface arises naturally in many physical applications where surface tension plays a role, as it is formally gradient flow for surface area of the interface.
It therefore also features prominently in many variational models, in topics ranging from inverse problems in imaging to computer vision, that use surface area as a penalty term.
The threshold dynamics scheme of Merriman, Bence, and Osher (MBO)~\cite{mbo92} represents the interface as the boundary $\partial\Sigma^0$ of an initial set $\Sigma^0$ and generates a discrete in time approximation to motion by mean curvature of the interface by alternating two simple operations: convolution of the indicator function $\mathbf{1}_{\Sigma^k}$ of the set $\Sigma^k$ at time step $k$ by a Gaussian, followed by thresholding:

\begin{center}
\fbox{\begin{minipage}[t]{0.8\columnwidth}
\textbf{Algorithm:}(MBO'92): Given a time step size $t>0$, alternate the following steps:
\begin{enumerate}
\item Convolution:
\begin{equation}
\psi^{k} = K_t * \mathbf{1}_{\Sigma^{k}}\label{eq:mbo1}
\end{equation}
\item Thresholding:
\begin{equation}
\label{eq:mbo2}
\Sigma^{k+1}=\left\{ x\,:\,\psi^{k}(x) \geq \lambda \right\} .
\end{equation}
\end{enumerate}
\end{minipage}}
\end{center}
where we write
\begin{equation*}
K_t(x) = \frac{1}{t^{\frac{d}{2}}} K \left( \frac{x}{\sqrt{t}} \right)
\end{equation*}
for a smooth convolution kernel $K:\mathbb{R}^d\to\mathbb{R}$ of total mass $2\lambda>0$ and sufficiently rapid decay at $|x| \to \infty$.
The kernel $K$ was chosen in \cite{mbo92} originally to be the Gaussian:
\begin{equation}
\label{eq:gaussian}
G(x) = \frac{1}{(4\pi)^\frac{d}{2}} \exp\left(-\frac{|x|^2}{4}\right)
\end{equation}
but choosing it something else was also raised as a possibility in the same work.

This implicit representation avoids explicit tracking of the interface and accommodates changes in topology.
The simplicity of the update ensures low per time step cost on uniform grids and is therefore a principal attraction of the method, but the standard scheme is only first-order accurate in time for smooth mean curvature flow.
Moreover, the scheme has many extensions, e.g. to anisotropic curvature flows via the use of more general convolution kernels than the Gaussian, see e.g. \cite{ruuth_merriman,elsey_esedoglu_anisotropy,esedoglu_jacobs} and references therein.

The unconditional stability of threshold dynamics is another attractive feature of the method. 
There are two analytical features of the method underlying this: Comparison principle (monotonicity) in the two-phase case, and energy stability in the form of a Lyapunov function identified in \cite{esedoglu_otto} that has the advantage of extending to vectorial setting of multiple phases.
Monotonicity of the two-phase scheme requires non-negativity of the convolution kernel in physical space, whereas energy dissipation relies on non-negativity of the kernel in the Fourier domain.
The first order in time consistency of the basic thresholding algorithm means, however, that the benefit of these very desirable stability properties are not fully realized.
Starting with the initial contribution of Ruuth \cite{ruuththesis,ruuth0}, it has therefore been a natural objective in the literature to identify high order accurate versions of the algorithm that are provably stable.

In the present paper, we contribute to this line of investigation by exhibiting a second order consistent in time version of threshold dynamics in three dimensions that is unconditionally energy stable.
In particular, it is a follow up to previous investigations \cite{zaitzeff1} and \cite{Selim21} that identified high order in time versions of threshold dynamics with provably unconditional stability, but only in two dimensions.
To our knowledge, the present study constitutes the only fully rigorous stability result for high order in time MBO schemes in dimensions greater than two.
It in particular provides reassurance that it may be possible to push recent advances in our rigorous understanding of this class of algorithms to high order accurate versions, perhaps even (we anticipate) eventually going beyond just motion by mean curvature.

The paper is organized as follows. 
Section~\ref{sec:Previouswork} reviews related work on higher-order threshold dynamics and variational time discretizations. 
Section~\ref{sec:scheme} introduces the new two-step threshold dynamics scheme, derives its consistency conditions, and constructs explicit convolution kernels satisfying those conditions.
Section~\ref{sec:stability} is devoted to stability: It establishes unconditional boundedness of a nonlocal energy associated with the new two-step scheme derived in Section ~\ref{sec:scheme}.
Section~\ref{sec:numerical_experiments} presents numerical experiments illustrating the accuracy of the proposed method.
The Appendix contains some barrier statements that preclude simpler, one-step versions of threshold dynamics algorithms from ever achieving high order accuracy in dimensions thee and higher.
They thus provide motivation for the multi-step schemes considered here.

\section{Previous work}
\label{sec:Previouswork}
Several approaches have been proposed to improve the temporal accuracy of threshold dynamics while retaining its simple computational structure. 
An early contribution is the Richardson extrapolation scheme introduced in Ruuth's Ph.D. thesis~\cite{ruuththesis}.
Numerical experiments indicated second-order accuracy for smooth interfaces in two and three dimensions, but the construction was not accompanied by a rigorous stability analysis. 
Subsequent developments have therefore sought to combine higher-order consistency with a comparison principle or a discrete energy estimate.

A natural idea is to replace the Gaussian in the original scheme with a more general convolution kernel, which has its origin in extensions of the method to anisotropic curvature motions \cite{ruuth_merriman,ishii_pires_souganidis} and, subsequently, to high order geometric motions such as Willmore flow ~\cite{grzibovskis_heintz,esedoglu_ruuth_tsai2}.
The possible relevance of the same idea for potentially high order accurate versions of the algorithm for curvature motion is mentioned in~\cite{heintz05}, although the authors focus on obtaining a more accurate evaluation of curvature at every time step.
An important distinction, emphasized in~\cite{zaitzeff1,Selim21}, is that a more accurate approximation of curvature does not by itself yield a higher-order in time discretization of curvature motion.
Second-order temporal consistency requires matching the displacement of the evolving interface through terms of order $t^2$, including contributions from the changing curvature of the interface during the span of one time step.

In~\cite{zaitzeff1}, the authors construct two threshold dynamics methods with detailed consistency calculations. 
The first method is second-order consistent in arbitrary spatial dimensions, but its stability is not established.
The second is multi-stage, and is shown to possess the very same nonlocal Lyapunov function associated with the variational formulation of threshold dynamics ~\cite{esedoglu_otto}; this energy is dissipated by the scheme regardless of the time step size, in any dimension.
However, the scheme is second-order consistent only in two dimensions.
It thus constitutes the first example of a provably energy stable threshold dynamics method that is second order consistent, but only in two dimensions.

Staying in the plane, \cite{Selim21} subsequently exhibited a one-step threshold dynamics scheme that is second order accruate and {\em monotone}, thus unconditionally stable.
The construction uses a single {\em positive} convolution kernel given by a finite linear combination of Gaussians.
The same work also establishes an obstruction in dimensions three and higher: no finite linear combination of (centered) Gaussians as the convolution kernel in a one-step threshold update can endow the scheme with second-order consistency.

More generally, one can take a broader perspective and study stability properties of high order consistent variational time discretizations of gradient flows.
Relevant in this context is the work of 
Matthes and Plazotta~\cite{matthes_plazotta2019}, who study a variational formulation of the BDF2 method on gradient flows, establishing an unconditional stability property in the form of energy boundedness.
Han, Esedo\u{g}lu, and Garikipati~\cite{han_esedoglu_garikipati} establish criteria for energy dissipation and energy boundedness of multistep, multistage, and mixed variational schemes in the same general setting of metric gradient flows in vector spaces. 
These developments are not immediately applicable to threshold dynamics type algorithms, since (1) curvature motion is only {\em formally} a gradient flow, and (2) the evolution is among {\em sets}, hardly a vector space.
Nevertheless, these developments provide valuable motivation for the new schemes proposed and their analysis  carried out in the present contribution.


\section{A Two-Step, Second-Order Consistent Scheme}
\label{sec:scheme}
Motion by mean curvature of a two dimensional surface in three dimensions given as the graph of a function $z = g(x,y)$ is described by the PDE:

\begin{equation}
\label{eq:MCM3d}
\left\{
\begin{split}
&\phi_t = \frac{ (1+\phi_y^2) \phi_{xx} + (1+\phi_x^2) \phi_{yy} - 2\phi_x \phi_y \phi_{x,y}}{1 + \phi_x^2 + \phi_y^2}\\
&\phi(x,y,0) = g(x,y).
\end{split}
\right.
\end{equation}

Assume the initial interface at step $k-1$ is given as the graph of a smooth function $g:\mathbb{R}^2\rightarrow \mathbb{R}$ with $g(0,0) = 0$ and $\frac{\partial g}{\partial x} = \frac{\partial g}{\partial y} = 0$, and the initial set is $\Sigma^{k-1} = \{(x,y,z)|z \leq  g(x,y)\}$. The Taylor expansion for the solution at time $t=0$ is:
\begin{equation}
\label{eq:exacttaylor3d}
\begin{split}
\phi(0,0,t)  &=t H(0,0) + \frac{1}{2} t^2 \left\{ \Delta^2 g(0,0) - 2H^3(0,0) + 6H(0,0) \kappa(0,0) \right\} + O(t^3)\\
&= t H(0,0) + \frac{1}{2} t^2 \left\{  \Delta_S H(0,0) + H^3(0,0) - 2H(0,0) \kappa(0,0) \right\} + O(t^3)
\end{split}
\end{equation}
where
\begin{equation}
\begin{split}
H(0,0) &= \Delta g(0,0) = g_{xx}(0,0) + g_{yy}(0,0)\\
\kappa(0,0) &= g_{xx}(0,0) g_{yy}(0,0) - g^2_{xy}(0,0)\\
\Delta_S H(0,0) &= \Delta^2 g(0,0) - 3H^3(0,0) + 8 H(0,0) \kappa(0,0).
\end{split}
\end{equation}

Our goal is to find a threshold dynamics algorithm such that the numerical solution is 2nd order accurate in time, and satisfies unconditional stability in the form of the boundedness of an energy that will be defined later. 

As shown in~\cite{Selim21}, no finite linear combination of Gaussians used as the convolution kernel in a one-step, single-stage MBO scheme can achieve second-order consistency in three dimensions. 
Moreover, Section~\ref{sec:motivation} establishes that, within this class of kernels, second-order consistency is incompatible with simultaneous nonnegativity in physical and Fourier space, even for planar curve shortening. 
These obstructions motivate the two-step threshold dynamics scheme developed here, which retains Gaussian convolution as its basic computational operation and combines second-order consistency in three dimensions with unconditional dissipation of a modified nonlocal energy.\\


We restrict attention to radially symmetric convolution kernels of the form
\begin{equation}
\label{eq:formofK}
K (x) = \sum_{j=1}^N c_j G_{\alpha_j} (x)
\end{equation}
For convenience, define
\begin{equation}
    \theta_K(p) = \sum_{j=1}^N c_j \alpha_j^{p/2}
\end{equation}

We focus on a two-step variant of MBO scheme:

\begin{center}
\fbox{\begin{minipage}[t]{0.8\columnwidth}
\textbf{Algorithm:}: Given a time step size $t>0$, alternate the following steps:
\begin{enumerate}
\item Convolution:
\begin{equation}
\psi^{k} = A_t * \mathbf{1}_{\Sigma^{k}} + B_t * \mathbf{1}_{\Sigma^{k-1}}\label{eq:multistep1}
\end{equation}
\item Thresholding:
\begin{equation}
\label{eq:multistep2}
\Sigma^{k+1}=\left\{ x\,:\,\psi^{k}(x) \geq \lambda \right\} .
\end{equation}
\end{enumerate}
\end{minipage}}
\end{center}


As we did in \cite{Selim21}, the Taylor expansion for the convolution with the $k-1$ step interface is:
\begin{equation}
\label{step0}
\begin{split}
K_t * \mathbf{1}_{\Sigma^{k-1}}(0,0,z) =& \frac{1}{2} \theta(0) + \frac{1}{24\sqrt{\pi}} \frac{z^3}{t^{3/2}} \theta(-3) \\
&- \frac{1}{2\sqrt{\pi}} \frac{z}{\sqrt{t}} \theta(-1) - \frac{1}{8\sqrt{\pi}} \frac{z^2}{\sqrt{t}} H(0,0) \theta(-1)\\
&+ \frac{3\sqrt{t} z H^2(0,0)}{8\sqrt{\pi}}\theta(1) \\
& - \frac{\sqrt{t} z \kappa(0,0)\theta(1)}{2\sqrt{\pi}}\\
& + \frac{\sqrt{t}}{2\sqrt{\pi}}H(0,0)\theta(1)\\
& + \frac{t^{3/2}}{4\sqrt{\pi}}\theta(3)\Delta^2 g(0,0)  -  \frac{5t^{3/2}}{8\sqrt{\pi}}\theta(3)H^3(0,0) +  \frac{3t^{3/2}}{2\sqrt{\pi}}\theta(3) H(0,0)\kappa(0,0)\\
&+ O(t^{5/2})
\end{split}
\end{equation}

We next expand the convolution with $\mathbf{1}_{\Sigma^k}$ in the
same coordinates. After time $t$, the height and gradient of the evolved graph at $(0,0)$ are both $O(t)$.
We therefore apply the graph expansion of \cite[Eqs.~(8.3)--(8.11)]{zaitzeff1} to each Gaussian in $K$. Substituting the Taylor expansions of the evolved graph and its spatial derivatives and collecting terms gives
\begin{equation}
\label{step1}
\begin{split}
K_t *  \mathbf{1}_{\Sigma_{k}}(0,0,z) =& \frac{1}{2} \theta(0) + \frac{1}{24\sqrt{\pi}} \frac{z^3}{t^{3/2}} \theta(-3) \\
&- \frac{1}{2\sqrt{\pi}} \frac{z}{\sqrt{t}} \theta(-1) - \frac{1}{8\sqrt{\pi}} \frac{z^2}{\sqrt{t}} H(0,0) \theta(-1)- \textcolor{red}{\frac{z^2 H(0,0)}{8\sqrt{\pi t}}\theta(-3)}\\
&+ \frac{\sqrt{t} z H^2(0,0)}{8\sqrt{\pi}}\left(3\theta(1) + \textcolor{red}{2\theta(-1) + \theta(-3)}\right)\\
& - \frac{\sqrt{t} z \kappa(0,0)\theta(1)}{2\sqrt{\pi}}\\
& + \frac{\sqrt{t}}{2\sqrt{\pi}}H(0,0)\left(\theta(1) + \textcolor{red}{\theta(-1)}\right)\\
& + \frac{t^{3/2}}{4\sqrt{\pi}}\left(\theta(3) + \textcolor{red}{2\theta(1) + \theta(-1)}\right)\Delta^2 g(0,0) \\
& -  \frac{t^{3/2}}{24\sqrt{\pi}}\left(15\theta(3) + \textcolor{red}{33\theta(1)+15\theta(-1) + \theta(-3)}\right)H^3(0,0)\\
& +  \frac{t^{3/2}}{2\sqrt{\pi}} \left(3\theta(3) + \textcolor{red}{7\theta(1) + 3\theta(-1)}\right)H(0,0)\kappa(0,0) +O(t^{5/2})
\end{split}
\end{equation}

Set $z = k_1 t + k_2  t^2 + O(t^3)$, combine the terms from 
\begin{equation}
     A_t *  \mathbf{1}_{\Sigma_{k}} + B_t *\mathbf{1}_{\Sigma_{k-1}}
\end{equation}
we get 
\begin{equation}
   A_t *  \mathbf{1}_{\Sigma_{k}} + B_t *\mathbf{1}_{\Sigma_{k-1}} = A_0 + A_1 \sqrt{t} + A_3 t^{3/2} + O(t^{5/2})
\end{equation}
where 
\begin{equation}
    A_0 = \frac{1}{2}\theta_A(0) + \frac{1}{2}\theta_B(0)
\end{equation}
and
\begin{equation}
    A_1 = \frac{1}{2\sqrt{\pi}}\left(-(\theta_A(-1)+\theta_B(-1))k_1 + H(0,0)(\theta_A(1) + \theta_A(-1) + \theta_B(1)\right)
 \end{equation}
 and 
\begin{align}
A_3 =\frac{1}{\sqrt{\pi}}\Bigg\{
&-\frac{k_2}{2}\bigl(\theta_A(-1)+\theta_B(-1)\bigr)
\nonumber\\
&+\frac{k_1^3}{24}
\bigl(\theta_A(-3)+\theta_B(-3)\bigr)
\nonumber\\
&-\frac{k_1^2 H(0,0)}{8}\bigl(\theta_A(-1)+\theta_A(-3)+\theta_B(-1)\bigr)
\nonumber\\
&+\frac{k_1 H^2(0,0)}{8}\bigl(3\theta_A(1)+2\theta_A(-1)+\theta_A(-3)+3\theta_B(1)\bigr)
\nonumber\\
&-\frac{k_1 \kappa(0,0)}{2}\bigl(\theta_A(1)+\theta_B(1)\bigr)
\nonumber\\
&+\frac{\Delta^2 g(0,0)}{4}\bigl(\theta_A(3)+2\theta_A(1)+\theta_A(-1)+\theta_B(3)\bigr)
\nonumber\\
&-\frac{H^3(0,0)}{24}\bigl(15\theta_A(3)+33\theta_A(1)+15\theta_A(-1)+\theta_A(-3)+15\theta_B(3)\bigr)
\nonumber\\
&+\frac{H(0,0)\kappa(0,0)}{2}\bigl(3\theta_A(3)+7\theta_A(1)+3\theta_A(-1)+3\theta_B(3)\bigr)
\Bigg\}.
\end{align}
 
Set $A_1 = 0$ we obtain the 
 \begin{equation}
 \label{eq:k1_theta}
     k_1 = \left(\frac{\theta_A(1)+\theta_A(-1) + \theta_B(1)}{\theta_A(-1) + \theta_B(-1)}\right)H(0,0):=c H(0,0)
 \end{equation}
 
Define
\[
\theta_K(p)
:= \theta_A(p)+\theta_B(p),\qquad p\in\mathbb{R}.
\]
Equivalently, if
\begin{equation}
\label{eq:ABdef}
A=\sum_{i=1}^N a_i G_{\alpha_i},
\qquad
B=\sum_{i=1}^N b_i G_{\alpha_i},
\end{equation}
then
\[
\theta_A(p)=\sum_{i=1}^N a_i\alpha_i^{p/2},\qquad\theta_B(p)
= \sum_{i=1}^N b_i\alpha_i^{p/2},
\]
and therefore
\[
\theta_K(p) = \sum_{i=1}^N \underbrace{(a_i+b_i)}_{=: c_i}\alpha_i^{p/2}
\]
where we defined $c_i$ as $c_i = a_i + b_i$.
Rewriting $A_3$ in terms of $\theta_K$ and $\theta_B$ (eliminating $\theta_A)$ gives
\begin{align}
A_3 = \frac{1}{\sqrt{\pi}} \Bigg\{
&-\frac{k_2}{2}\theta_K(-1) +\frac{k_1^3}{24}\theta_K(-3)
\nonumber\\
&-\frac{k_1^2H(0,0)}{8}\Big(\theta_K(-1)+\theta_K(-3)-\theta_B(-3)\Big)
\nonumber\\
&+\frac{k_1H^2(0,0)}{8}\Big(3\theta_K(1)+2\theta_K(-1)+\theta_K(-3)-2\theta_B(-1)-\theta_B(-3)\Big)
\nonumber\\
&-\frac{k_1\kappa(0,0)}{2}\theta_K(1)
\nonumber\\
&+\frac{\Delta^2g(0,0)}{4}\Big(\theta_K(3)+2\theta_K(1)+\theta_K(-1)-2\theta_B(1)-\theta_B(-1)\Big)
\nonumber\\
&-\frac{H^3(0,0)}{24}\Big(15\theta_K(3)+33\theta_K(1)+15\theta_K(-1)+\theta_K(-3)
\nonumber\\
&\hspace{35mm}-33\theta_B(1)-15\theta_B(-1)-\theta_B(-3)\Big)
\nonumber\\
&+\frac{H(0,0)\kappa(0,0)}{2}
\Big(3\theta_K(3)+7\theta_K(1)+3\theta_K(-1)
\nonumber\\
&\hspace{35mm}-7\theta_B(1)-3\theta_B(-1)\Big)
\Bigg\}.
\end{align}

Setting $A_3=0$, we obtain
\[
k_2 =
c_{\Delta}\Delta^2 g(0,0)
+
c_{H^3}H^3(0,0)
+
c_{HK}H(0,0)\kappa(0,0),
\]
where
\begin{equation}
\label{eq:c_delta}
c_{\Delta} =
\frac{
\theta_K(3)
+2\theta_K(1)
+\theta_K(-1)
-2\theta_B(1)
-\theta_B(-1)
}{2\theta_K(-1)},
\end{equation}
\[
\begin{aligned}
c_{H^3}
=
\frac{1}{12\theta_K(-1)}
\Big[
&c^3\theta_K(-3)
\\
&-3c^2
\big(
\theta_K(-1)
+\theta_K(-3)
-\theta_B(-3)
\big)
\\
&+3c
\big(
3\theta_K(1)
+2\theta_K(-1)
+\theta_K(-3)
-2\theta_B(-1)
-\theta_B(-3)
\big)
\\
&-\big(
15\theta_K(3)
+33\theta_K(1)
+15\theta_K(-1)
+\theta_K(-3)
\\
&\qquad
-33\theta_B(1)
-15\theta_B(-1)
-\theta_B(-3)
\big)
\Big],
\end{aligned}
\]
and
\[
c_{HK}
=
\frac{
(7-c)\theta_K(1)
+3\theta_K(3)
+3\theta_K(-1)
-7\theta_B(1)
-3\theta_B(-1)
}{
\theta_K(-1)
}.
\]

We set ($\ref{eq:k1_theta}) = 2$, then 
\begin{equation}
    \label{eq:theta_B_n1}
    \theta_B(-1) = \theta_K(1) - \theta_K(-1).
\end{equation}

Then set $(\ref{eq:c_delta}) = 2$, and use (\ref{eq:theta_B_n1}), then the equation can be simplified as

\begin{equation}
\label{eq:theta_B_1}
2\theta_B(1) = \theta_K(3)+2\theta_K(1) -3\theta_K(-1) - \theta_B(-1) = \theta_K(3) + \theta_K(1) - 2\theta_K(-1)
\end{equation}

Then, use (\ref{eq:theta_B_n1}) and (\ref{eq:theta_B_1}) in $c_{H^3} = -4$, we have
\begin{equation}
    \label{eq:ch3}
    \begin{split}
        7\theta_B(-3) &= 15\theta_K(1)+15\theta_K(3) - 33 \theta_K(-1) - \theta_K(-3) - 3\theta_B(-1) - 33\theta_B(1) \\
    \end{split}
\end{equation}

Then, use (\ref{eq:theta_B_n1}) and (\ref{eq:theta_B_1}) in $c_{H\kappa} = 12$, we have
\begin{equation}
\label{eq:cHkappa}
3\theta_K(1) + \theta_K(3) - 2\theta_K(-1) = 0
\end{equation}

Use (\ref{eq:cHkappa}) and (\ref{eq:theta_B_1}) in \ref{eq:ch3} to further simplify it, we get:
\begin{equation}
    \label{eq:cH3_update}
    \theta_B(-3) = -\frac{1}{7}\theta_K(-3)
\end{equation}

\begin{figure}
    \centering
    \includegraphics[width=0.8\linewidth]{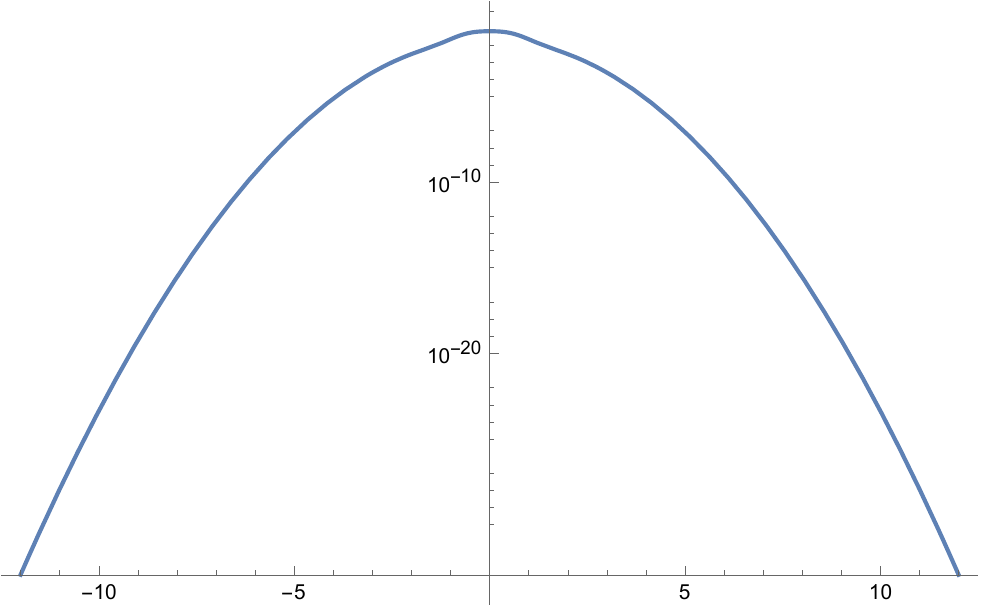}
    \caption{Fourier Transform of K on a Logarithmic Scale}
    \label{fig:fourier_transform}
\end{figure}

Use (\ref{eq:cHkappa} in \ref{eq:theta_B_1} to further simplify it, we get:
\begin{equation}
    \label{eq:eq_theta_b1_UPDATE}
    \theta_B(1) = -\theta_K(1)
\end{equation}
To summarize, eventually, the equations are: 
 \begin{align*}
   &\theta_K(3) = 2\theta_K(-1) - 3\theta_K(1)  \nonumber\\
   &\theta_B(1) = -\theta_K(1)\nonumber\\
   &\theta_B(-1) = \theta_K(1) - \theta_K(-1)\nonumber\\
   &\theta_B(-3)= - \frac{1}{7}\theta_K(-3)\nonumber
 \end{align*}
 To normalize $K$ to have unit mass, we may also assume 
 \[
 \theta_K(0) = 1
 \]
 The consistency equations are now fully converted into five simple equations for $\theta_B$ and $\theta_K$.
Choose 
 \begin{equation}
\label{eq:as}
 \alpha_1 = \frac{1}{2}, \qquad \alpha_2 = 1,\qquad \alpha_3 = 2, \qquad \alpha_4 = 4.
 \end{equation}
 and set $b_1 = 0$, $c_1 = \frac{7}{20}$, $c_4 = -\frac{21}{40}$.
Then, use the five equations to solve for the remaining five coefficients: $b_2$, $b_3$, $b_4$, as well as $c_2$ and $c_3$.
This way, the coefficients $b_1,b_2,b_3,b_4$ turn out to be
 \begin{align}
\label{eq:bs}
&b_1  = 0\\
 & b_2 = -\frac{39}{80} - \frac{\sqrt{2}}{160}\\
 &b_3 = -\frac{33}{280} + \frac{1101\sqrt{2}}{1120}\\
 &b_4 = -\frac{51}{40} + \frac{\sqrt{2}}{8}
 \end{align}
and the coefficients $c_1,c_2,c_3,c_4$ are
\begin{align}
\label{eq:cs}
   &c_1 = \frac{7}{20}\\
   &c_2 = \frac{930 - 723\sqrt{2}}{1120}\\
   &c_3 = \frac{386+723\sqrt{2}}{1120}\\
   &c_4 = -\frac{21}{40}.
\end{align}
The resulting kernel $K$, a linear combination of Gaussians, satisfies the following important structural property for the variational interpretation of threshold dynamics schemes:
\begin{claim}
\label{claim:fourier}
    The kernel 
    \[
    K := \sum_{i=1}^4 c_iG_{\alpha_i}
    \]
    with $\alpha_i$ given by (\ref{eq:as}), $b_i$ given by (\ref{eq:bs}), and $c_i$ given by (\ref{eq:cs}), has nonnegative Fourier transform:
    \[
    \widehat{K}(\xi) \geq 0
    \]
\end{claim}
\begin{proof}
    The Fourier transform of \(K_t\) is
    \begin{align*}
        \widehat{K} &=  \frac{1}{2\sqrt{2}\pi^{\frac{3}{2}}}\sum_{i=1}^4 c_i e^{-\alpha_i(|\xi|^2)}\\
         &= \frac{1}{2\sqrt{2}\pi^{\frac{3}{2}}}\left(\frac{7}{20}e^{-\frac{1}{2}|\xi|^2} + \left(\frac{930 - 723\sqrt{2}}{1120}\right)e^{-|\xi|^2} +  \frac{386+723\sqrt{2}}{1120} e^{-2|\xi|^2} -\frac{21}{40} e^{-4|\xi|^2}\right)
    \end{align*}
    Let $y = e^{-\frac{1}{2}|\xi|^2}$, then $y \in (0,1]$, and let
    \[
    P(y) = \frac{7}{20} + \left(\frac{930 - 723\sqrt{2}}{1120}\right)y +  \frac{386+723\sqrt{2}}{1120} y^3 -\frac{21}{40} y^7,
    \]
    then $P(y) \geq 0$ implies $ \widehat{K} = \frac{y}{2\sqrt{2}\pi^{\frac{3}{2}}}P(y) \geq 0$.
    
    \noindent Since \(\frac{930 - 723\sqrt{2}}{1120} \approx -0.0825682 < 0\), and 
     use $y\in(0,1]$, we have 
 \[
 P(y) \geq   \frac{7}{20} +\frac{930 - 723\sqrt{2}}{1120} + y^3\left(\frac{386+723\sqrt{2}}{1120} - \frac{21}{40}\right)
 \]
 Then since 
 $\frac{7}{20} +\frac{930 - 723\sqrt{2}}{1120}>0$, and  \(
    \frac{386+723\sqrt{2}}{1120} - \frac{21}{40} \approx 0.732568 > 0
    \), 
    \[
      P(y) \geq Cy^3 + D
    \]
    where $C>0, D>0$, therefore when $y\in(0,1]$, $P(y)\geq 0$. We also include a logarithmic plot of $\widehat{K}$ in Figure~\ref{fig:fourier_transform}.
\end{proof}

\section{Unconditional Energy Stability}
In this section, we first recall from \cite{esedoglu_otto} the variational, {\em minimizing movements} formulation of the original threshold dynamics algorithm (\ref{eq:mbo1}) \& (\ref{eq:mbo2}) that in particular identifies a nonlocal approximation to perimeter as a Lyapunov function.
We then extend this formulation to the {\em two-step} version of threshold dynamics (\ref{eq:multistep1}) \& (\ref{eq:multistep2}) introduced in Section \ref{sec:scheme}, and identify conditions that imply boundedness of the Lyapunov function from \cite{esedoglu_otto} for that family of two-step schemes.
The upshot, formulated in Theorem \ref{upshot}, is that the choice of kernels identified in Section \ref{sec:scheme} that endow two-step scheme (\ref{eq:multistep1}) \& (\ref{eq:multistep2}) with second order consistency in three dimensions satisfy our conditions; we thus exhibit for the first time a version of threshold dynamics that is second order in time in $\mathbb{R}^3$ (and therefore also in $\mathbb{R}^2$), with provable unconditional stability.

\label{sec:stability}
Given a centrally symmetric convolution kernel $K$, our starting point is the associated energy
\begin{equation*}
    E^K(u) = \int (1-u) K * u \, dx
\end{equation*}
that plays a central role in the minimizing movements formulation of one-step threshold dynamics schemes.
It turns out to give a nonlocal approximation to perimeter.
We will use as {\em movement limiter} quadratic costs of the form
\begin{equation*}
    F^K(u) = \int u K * u \, dx
\end{equation*}
and it will be convenient to introduce the notation:
\begin{equation}
Q^K(u,v) = \int u K*v \, dx \mbox{ so that } F^K(u) = Q^K(u,u).
\end{equation}
Note the important immediate implication: If $\widehat{K}\geq 0$, then $F^K(u) \geq 0$ for all $u$.
However, we do not assume this structural assumption on every convolution kernel that appears in what follows.

First, we have the following variational characterization of the two-step scheme (\ref{eq:multistep1}) \& (\ref{eq:multistep2}) of Section \ref{sec:scheme}:
\begin{claim} Discrete in time evolution $\{ u_k \}$ generated by scheme (\ref{eq:multistep1}) \& (\ref{eq:multistep2}) satisfies
\begin{equation}
\label{optimization}
   u_{k+1} \in \argmin_{u}~ E^K(u) +  F^A(u-u_k) + F^B(u-u_{k-1})
\end{equation}
where $u_k = \mathbf{1}_{\Sigma_k}$, and $A + B = K$ .
\end{claim}

\begin{proof}
    \begin{align*}
    E^K(u) &= \int (1-u) K * u \, dx\\
    &= \int K*u dx - \int u K*u \, dx \\
    & = \int u \, dx - \int u K  * u \, dx
    \end{align*}
    and 
    \begin{align*}
        F^A(u-u_k) &= \int (u-u_k) A * (u-u_k) \, dx \\
        & = \int u A * u \, dx - 2 \int u A * u_k \, dx + C_A.
    \end{align*}
    Similarly, 
     \begin{align*}
        F^B(u-u_{k-1}) &= \int (u-u_{k-1}) B * (u-u_{k-1}) \, dx \\
        & = \int u B * u \, dx - 2 \int u B * u_{k-1} \, dx + C_B.
    \end{align*}
    Then, combining the three terms, we get
    \begin{align*}
    E^K(u) + F^A(u-u_k) + F^B(u-u_{k-1}) &= \int u \, dx -\int u K*u \, dx + \int u A*u \, dx + \int u B*u \, dx \\ &\qquad
    -2\int u A*u_k \, dx 
    -2 \int u B*u_{k-1} \, dx +C
    \end{align*}
    where $C = C_A+C_B$. Since $K = A+B$, we have
    
    \begin{multline*}
     \argmin_u E^K(u) + F^A(u-u_k) + F^B(u-u_{k-1})\\
     = \argmin_u \left\{\int u \big( 1 - 2A*u_k - 2B*u_{k-1} \big) \,dx \right\}
    \end{multline*}
Thus, 
\begin{equation}
u_{k+1}=
\begin{cases}
0, & \text{if } A \ast u_k + B \ast u_{k-1} \le \dfrac{1}{2},\\[4pt]
1, & \text{if } A \ast u_k + B \ast u_{k-1} > \dfrac{1}{2}
\end{cases}
\end{equation}
satisfies (\ref{optimization}).
\end{proof}

Next, we make precise what we mean by unconditional energy stability:

\begin{definition}
\label{def:relaxed_stability}
We call scheme (\ref{eq:multistep1}) \& (\ref{eq:multistep2}) unconditionally energy stable if given any $u_0$ \& $u_1$, there exists a constant $C = C(K,u_0,u_1)$ depending only on the kernel $K$ and the initial data $u_0$ \& $u_1$ such that
\begin{equation}
\label{eq:boundedenergy}
E^K(u_k) \leq C \mbox{ for all } k=0,1,2,\ldots
\end{equation}
\end{definition}
\medskip

\noindent Verifying Definition \ref{def:relaxed_stability} will require conditions on the kernels $K$, $A$, and $B$.
Our approach to doing so will rest on verifying the energy bound
\begin{equation}
\label{eq:bound}
    E^K(u_{k+1}) + \alpha F^K(u_{k+1} - u_{k}) \leq E^K(u_{k}) + \beta F^K(u_{k} - u_{k-1})
\end{equation}
for some $\alpha \geq \beta$.
Naturally, we may interpret (\ref{eq:bound}) as identifying a modified Lyapunov function $\mathcal{E}^K(u,v)$ on pairs $(u_k,u_{k-1})$ of consecutive iterates $u_k$ \& $u_{k-1}$ generated by the two-step scheme (\ref{eq:multistep1}) \& (\ref{eq:multistep2}), given by
\begin{equation}
\mathcal{E}^K(u,v) = E^K(u) + \beta F^K(u-v)
\end{equation}
as (\ref{eq:bound}) implies
\begin{equation}
\mathcal{E}^K(u_{k+1},u_k) \leq \mathcal{E}^K(u_k,u_{k-1}).
\end{equation}
Moreover, $E^K \geq 0$ and  $F^K \geq 0$ provided that $\widehat{K} \geq 0$; under this additional condition on $K$, (\ref{eq:bound}) implies
\begin{equation}
E^K(u_k) \leq E^K(u_1) + \beta F^K(u_1-u_0)
\end{equation}
verifying (\ref{eq:boundedenergy}) and therefore implying that scheme (\ref{eq:multistep1}) \& (\ref{eq:multistep2}) satisfies Definition \ref{def:relaxed_stability}.

Therefore, we now investigate whether there exists a kernel $K$ of the form (\ref{eq:formofK}) such that
\begin{enumerate}
    \item $\widehat{K} \geq 0$,
    \item Scheme (\ref{eq:multistep1}) \& (\ref{eq:multistep2}) is second order consistent, and 
    \item Scheme (\ref{eq:multistep1}) \& (\ref{eq:multistep2}) satisfies (\ref{eq:bound}).
\end{enumerate}
To that end, we first have the following criterion that helps verify (\ref{eq:bound}):
\begin{lemma}[Energy stability]
\label{lem:modified-stability}
Let \(K=A+B\).
Assume
\[
\widehat K(\xi)\ge0 \text{ for all }\xi.
\]
Also assume there exists \(0<q<1/2\) such that
\begin{equation}
\label{eq:BK_q_inequality}
|\widehat B(\xi)|\leq\ q\widehat  K(\xi)
\text{ for all }\xi.
\end{equation}
Then the two-step threshold dynamics scheme (\ref{eq:multistep1}) \& (\ref{eq:multistep2}) 
satisfies
\[
E^K(u_{k+1})+(1-q)F^K(u_{k+1}-u_k)\le
E^K(u_k)+qF^K(u_k-u_{k-1}).
\]
Therefore, inequality (\ref{eq:bound}) is satisfied with
\[
\alpha=1-q \text{ and }\beta=q
\]
where $\alpha > \beta$.
Consequently, scheme (\ref{eq:multistep1}) \& (\ref{eq:multistep2}) is unconditionally energy stable in the sense of Definition \ref{def:relaxed_stability}.
\end{lemma}

\begin{proof}
    Let $\delta_k = u_k - u_{k-1}$.
    Since 
    \[
    u_{k+1} \in \argmin_{u\in\{0,1\}} \Big\{E^K(u) + F^A(u-u_{k}) + F^B(u-u_{k-1})\Big\},
    \]
    we have 
    \begin{equation}
    \label{eq:energy_minimizer}
    E^K(u_{k+1}) + F^A(\delta_{k+1}) + F^B(u_{k+1}-u_{k-1}) \leq E^K(u_{k}) + F^B(\delta_k)
    \end{equation}

    \noindent Then write \(u_{k+1}-u_{k-1} = u_{k+1}-u_{k}+u_{k} - u_{k-1} = \delta_{k+1} + \delta_k\), and expand \(F^B(u_{k+1} - u_{k-1})\).
    We get
    \begin{equation}
    \label{eq:bound1}
    F^B(u_{k+1} - u_{k-1}) = F^B(\delta_{k+1}) +  F^B(\delta_k) + 2 Q^B (\delta_{k+1} \, , \, \delta_k)
    \end{equation}
    We can bound $Q^B(\delta_{k+1},\delta_k)$ as follows:
    \begin{align}
    |Q^B(\delta_{k+1},\delta_k)| &\leq  \int |\widehat{B}| \, |\widehat{\delta_{k+1}}| \, |\widehat{\delta_k}| \, d\xi \;\; \text{(by Plancherel)}\\
    &\leq q \int \widehat{K} \,|\widehat{\delta_{k+1}}| \, |\widehat{\delta_k}| \,d\xi \;\; \text{(by hypothesis (\ref{eq:BK_q_inequality})})\\
    &\leq q \left(\int \widehat{K}|\widehat{\delta_{k+1}}|^2 \, d\xi\right)^{\frac{1}{2}} \left(\int \widehat{K} |\widehat{\delta_k}|^2 \, d\xi\right)^{\frac{1}{2}} \;\; \text{(Cauchy-Schwarz)}\\
    & = q F^K(\delta_{k+1})^{\frac{1}{2}} \, F^K(\delta_k)^{\frac{1}{2}} 
    \end{align}
    Using \(2\sqrt{xy} \leq x+y\), this shows
    \begin{equation}
    \label{eq:bound2}
    |Q^B(\delta_{k+1},\delta_k)| \leq \frac{q}{2} \left(F^K(\delta_{k+1})+F^K(\delta_k)\right).
    \end{equation}
    Rearranging (\ref{eq:energy_minimizer}) and using (\ref{eq:bound1}) \& (\ref{eq:bound2}), we get 
    \begin{equation}
     E^K(u_{k+1}) + F^K(\delta_{k+1}) - q \left(F^K(\delta_{k+1})+ F^K(\delta_k)\right) \leq E^K(u_{k}).
    \end{equation}
    Rearranging again and recalling the definition of $\delta_k$ gives
    \[
     E^K(u_{k+1}) + (1-q)F^K(u_{k+1}-u_{k})  \leq E^K(u_{k})  + q F^K(u_{k}-u_{k-1})
    \]
    Hypothesis \(q\leq \frac{1}{2}\) ensures this last inequality implies (\ref{eq:bound}) with $\alpha=1-q$, $\beta=q$, and $\alpha\geq \beta$. 
    Energy stability as expressed in Definition \ref{def:relaxed_stability} then follows from (\ref{eq:bound}), as explained right before Lemma \ref{lem:modified-stability}. 
\end{proof}

\begin{figure}
    \centering
    \includegraphics[width=0.8\linewidth]{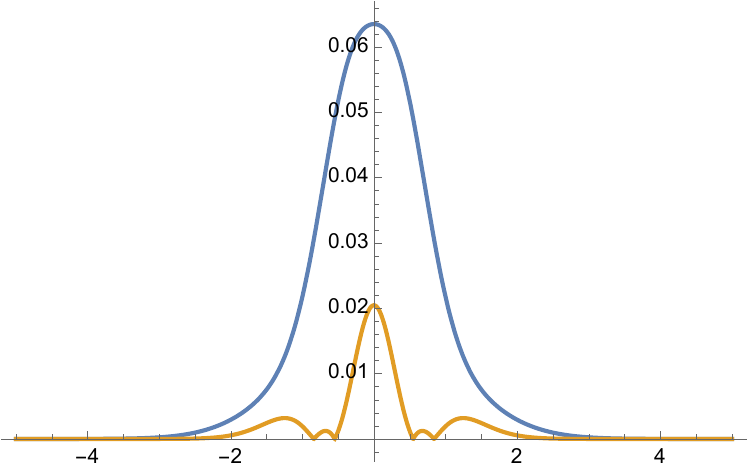}
    \caption{Blue: graph of $\widehat{K}$; Orange: graph of $|\widehat{B}|$.}
    \label{fig:K_vs_B}
\end{figure}

Finally, we show that the kernel construction given in Section \ref{sec:scheme} which, when used as the convolution kernel in Algorithm (\ref{eq:multistep1}) \& (\ref{eq:multistep2}) yields a second order consistent in time scheme for mean curvature motion, satisfies the hypothesis of Lemma \ref{lem:modified-stability}.
\begin{claim}
\label{upshot}
   Let the convolution kernel $K$ be given by (\ref{eq:formofK}), where the $\alpha_i$ are given by (\ref{eq:as}), and the $c_i$ and the $b_i$ are given by (\ref{eq:cs}) and (\ref{eq:bs}), respectively.
   Then, there exist a $0<q<\frac{1}{2}$, such that
   \[
   |\widehat B(\xi)|\leq\ q\widehat  K(\xi) \qquad\text{for all }\xi
   \]
\end{claim}

\begin{proof}
  Let $q = \frac{2}{5}$. The inequality is equivalent with
  \[
   \widehat K(\xi) \pm \frac{5}{2}  \widehat B(\xi) \geq 0.
  \]
  Let $y = e^{-\frac{1}{2}|\xi|^2} \in (0,1]$ and factor out the common constant of $\widehat{K}$ and $\widehat{B}$, i.e. 
  \[
   \widehat K(\xi) \pm \frac{5}{2}  \widehat B(\xi) = C F^{\pm}(y)
  \]
  where $C>0$. In particular, we have
  \[
  F^{+}(y) := \widehat K(y) + \frac{5}{2}  \widehat B(y) = \frac{7}{20} -\frac{870+1481 r}{2240} y + \frac{112 + 6951 r}{2240} y^3 + \frac{-297 + 25 r}{80} y^7
  \]
 and
 \[
 F^{-}(y) := \widehat K(y) - \frac{5}{2}  \widehat B(y) = \frac{7}{20} + \frac{4590-1411 r}{2240} y + \frac{1432-4059r}{2240} y^3 + \frac{213-25r}{80} y^7
 \]
 where $r = \sqrt{2} \in [\frac{7}{5},\frac{10}{7}]$.
 Therefore, we can further find a lower bound for $F^{+}(y)$ and $F^{-}(y)$ using the fact that $r = \sqrt{2} \in [\frac{7}{5},\frac{10}{7}]$.
 Thus
 \[
 F^{+}(y) \geq \frac{7}{20} - \frac{1045}{784}y+ \frac{7031}{1600}y^3 -\frac{10}{3}y^7 \geq \frac{7}{20} - \frac{4}{3}y + \frac{13}{3}y^3 -\frac{10}{3}y^7 
 \]
 and 
 \[
 F^{-}(y) \geq \frac{7}{20} +y - 2y^3 + 2y^7 
 \]
 First consider $F^{+}(y)$. When $y\in (0,\frac{1}{2}]$, 
 we have
 \[
 y^7 \leq y^3(\frac{1}{2})^4 = \frac{y^3}{16}.
 \]
Thus, 
\[
F^{+}(y) \geq \frac{7}{20} - \frac{4}{3}y + \frac{33}{8}y^3 \geq  \frac{7}{20} - \frac{4}{3}y + 4y^3 
\]
Let 
\[
\ell(y) := \frac{7}{20} - \frac{4}{3}y + 4y^3 
\]
and then 
\[
\ell'(y) = -\frac{4}{3} + 12 y^2
\]
$\ell(y)$ achieve its minimun at $y = \frac{1}{3}$, and $\ell(\frac{1}{3}) = \frac{29}{540} >0$.\\
Then consider $y\in(\frac{1}{2},1]$. Let 
\[
L^+(y) = \frac{7}{20} - \frac{4}{3}y + \frac{13}{3}y^3 -\frac{10}{3}y^7  = \frac{7}{20} + \frac{y}{3}h(y^2)
\]
where 
\[
h(x):= -4 + 13x - 10 x^3
\]
since $h''(x) = -60x \leq 0$ since $x = y^2 \in [\frac{1}{4},1]$, $h(x)$ is concave, then $h(x)$ achieves its minimum at boundary, i.e. at $x = \frac{1}{4}$ or $x=1$. 
\[
h(x) \geq \min\{h(\frac{1}{4}),h(1)\} = -1. 
\]
Thus, 
\[
L^+(y) \geq \frac{7}{20} + \frac{1}{3}(-1) >0
\]
Taken together, we have shown that 
\[
F^+(y) \geq 0 
\] for $y\in(0,1] $.
Next, consider $F^-(y)$. Let 
\[
g(x):= 1-2x + 2x^3
\]
and then 
\[
F^-(y) \geq \frac{7}{20} +y g(y^2)
\]
Compute
\[
g'(x) = -2 + 6 x^2 
\] and therefore 
$g(x)$ attains its minimum at $x = \frac{1}{\sqrt{3}}$, and $g(\frac{1}{\sqrt{3}}) = 1-\frac{4}{3\sqrt{3}} > 0$. Thus $F^-(y) \geq \frac{7}{20} > 0$. 
\end{proof}
\medskip

We summarize the immediate implication of Claim \ref{claim:fourier}, Lemma \ref{lem:modified-stability}, Claim \ref{upshot}, and the whole kernel construction of Section \ref{sec:scheme}:

\begin{theorem}
Let the convolution kernels $A$ \& $B$ of
Algorithm (\ref{eq:multistep1}) \& (\ref{eq:multistep2}) be given by (\ref{eq:ABdef}) the coefficients $\alpha_i$, $b_i$, $c_i$ and $a_i$ in which are given by (\ref{eq:as}), (\ref{eq:bs}), (\ref{eq:cs}), and $a_i = c_i - b_i$.
Then Algorithm (\ref{eq:multistep1}) \& (\ref{eq:multistep2}) is second order consistent with motion by mean curvature in dimensions $d\leq 3$.
Moreover, it is unconditionally energy stable in the sense of Definition \ref{def:relaxed_stability}, the convolution kernel $K$ in which is given by (\ref{eq:formofK}), i.e. $K=A+B$.
\end{theorem}

\section{Numerical Experiments}
\label{sec:numerical_experiments}

We demonstrate that second order accuracy (in time) is indeed achieved by Algorithm \ref{eq:multistep1} and \ref{eq:multistep2} using the convolution kernels constructed  in Section \ref{sec:scheme}.
To that end, and to minimize any potential issues with insufficient spatial resolution, we implement the algorithm {\bf 1.} in the radial case to test on a shrinking sphere, and {\bf 2.} in case the interface is given as the periodic graph of a function.

\begin{figure}[h]
    \centering
    \includegraphics[width=0.8\linewidth]{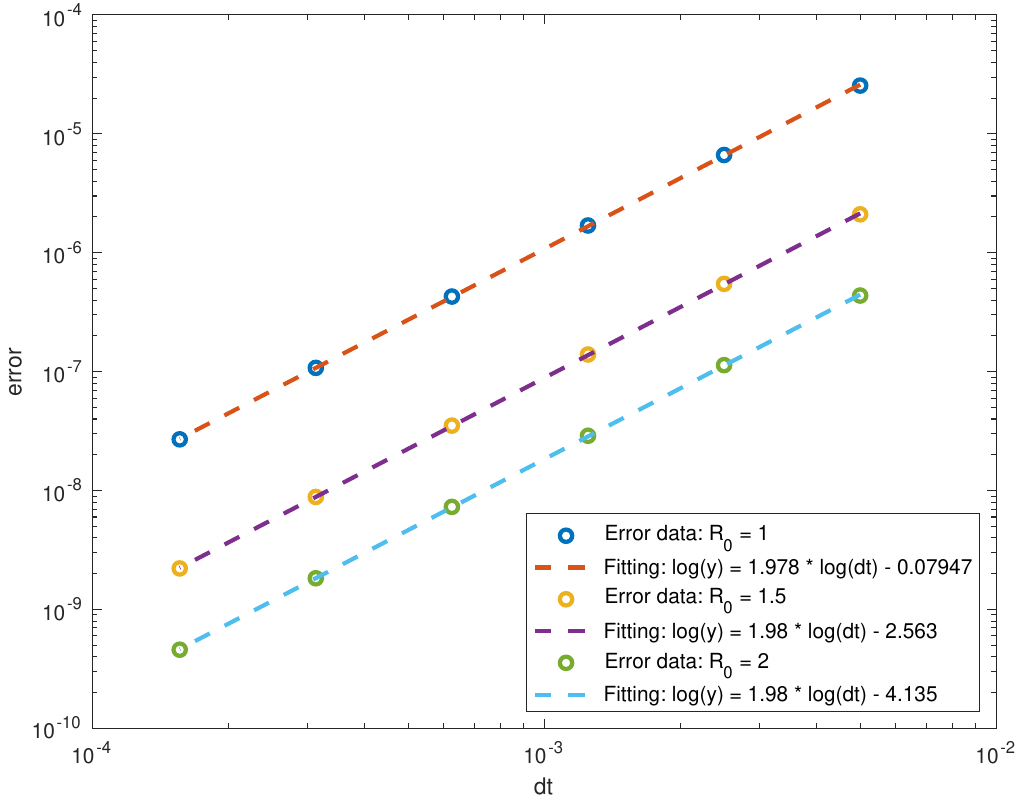}
    \caption{Global-in-time error, for initial condition given by spheres of radii $R_0=1,1.5,2$.}
    \label{fig:sphere_test}
\end{figure}

For the shrinking sphere test, we test the global in time error by fixing a final time $T = 0.1$ and varying the number of time steps $N \in \{16, 32, 64, 128, 256, 512\}$, starting from initial radii of $R_0=1,1.5$, and $2$.
In this case, the exact solution of curvature motion is given by $\sqrt{R_0^2 - 4t}$.
The convolution in the algorithm is calculated very accurately in polar coordinates.
The expected rate of decay of the global error in time is $O(t^2)$; we observe $\approx O(t^{1.98})$ as shown in Figure \ref{fig:sphere_test}.

\begin{figure}[h]
\centering
\includegraphics[width=0.9\linewidth]{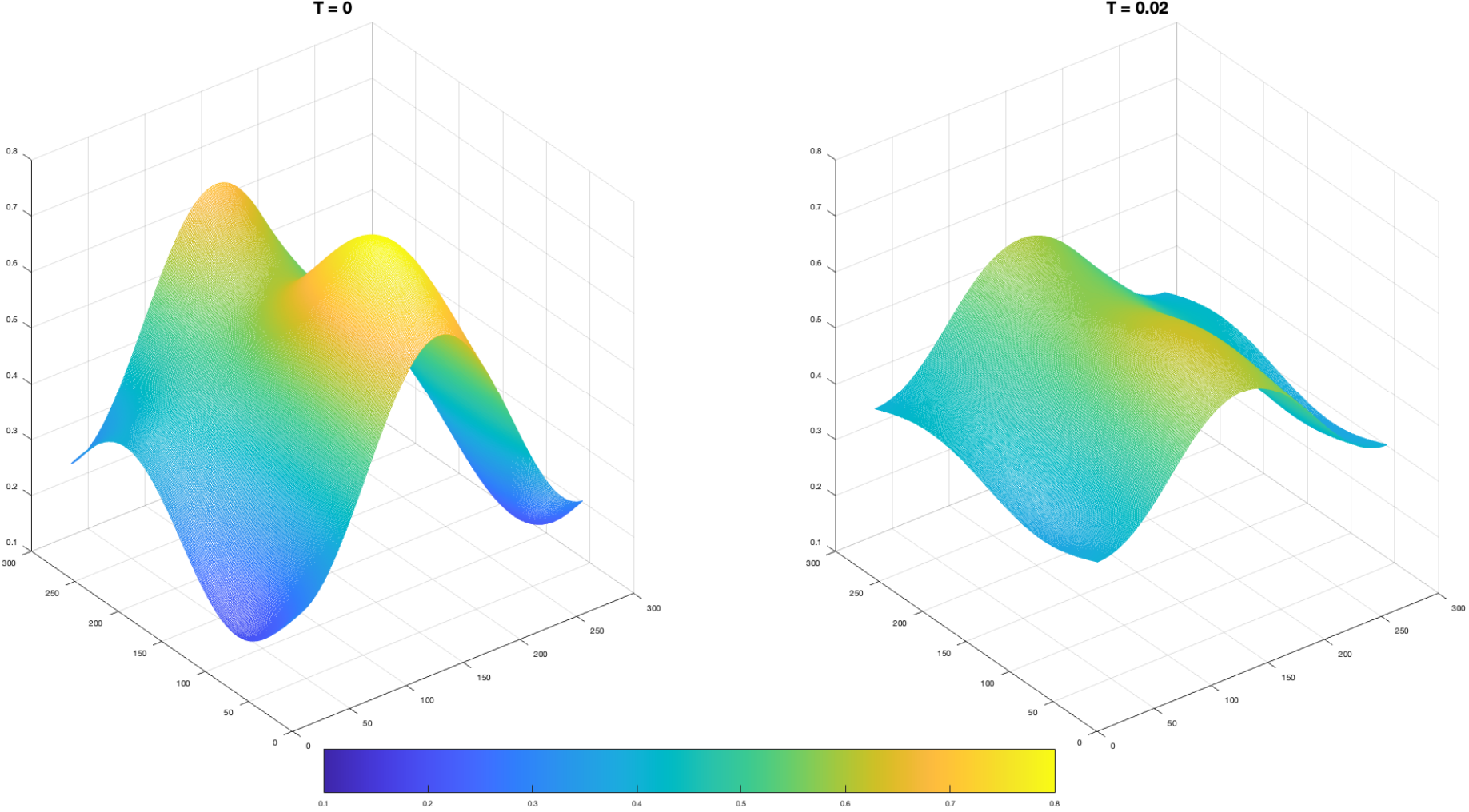}
\caption{Left: Graph of the function
$f(x,y)= -\frac{1}{10} \cos(2\pi y)\sin(2\pi x) - \frac{1}{5}\cos(2\pi y) + \frac{1}{2}$.
Right: The surface evolved by mean curvature flow up to time $T=0.02$.}
\label{fig:case1}
\end{figure}

We then test our algorithm using the kernels obtained above on the graph of the first periodic function

\[f(x,y) = -\frac{1}{10} \cos(2\pi y)\sin(2\pi x) - \frac{1}{5}\cos(2\pi y) + \frac{1}{2}\qquad (x,y)\in[0,1]^2,
\]
\noindent whose graph is shown in Figure~\ref{fig:case1}. We define the initial set by

\[
\Sigma^0 = \{(x,y,z): z\leq f(x,y)\}.
\]

\noindent We fix the final time \(T=0.02\), and consider the time-step sizes

\[
\Delta t \in \{0.0025,\;0.00125,\;0.000625,\;0.03125,\;0.00015625\},
\]
\noindent with the fixed spatial resolutions $\Delta x = \frac{1}{256}$.

Since the proposed method is a two-step scheme, an accurate approximation of
$\Sigma(-\Delta t)$ is required to initialize the computation. For each value of $\Delta t$, we obtain an accurate approximation

\[
\Sigma^{-1} \approx \Sigma(-\Delta t)
\]
Let $f_0$ be the prescribed initial graph height.
We construct a starting height at time $-\Delta t$ by polynomial
extrapolation from forward solutions of graph mean curvature flow.
On a periodic uniform grid of spacing $h = \frac{\Delta x}{4}$, let $\mathcal F_h$ denote the centered second-order finite-difference approximation of
\[
\mathcal F(f)=
\frac{(1+f_y^2)f_{xx}-2f_xf_yf_{xy}+(1+f_x^2)f_{yy}}
     {1+f_x^2+f_y^2}.
\]
Starting from $U^0=f_0$, we compute
\begin{equation}
U^{n+1}=U^n+\delta t\,\mathcal F_h(U^n),
\qquad n=0,\ldots,4m-1,
\qquad \delta t=\frac{\Delta t}{m}.
\label{eq:forward-euler}
\end{equation}
The four saved states $U_j:=U^{jm}$ approximate $f(\cdot,j\Delta t)$,
for $j=1,\ldots,4$.  
The starting height is defined by
\begin{equation}
f_{\mathrm{prev}}
=5f_0-10U_1+10U_2-5U_3+U_4.
\label{eq:backward-extrapolation}
\end{equation}
These coefficients are obtained by evaluating at $t=-\Delta t$ the
degree-four Lagrange polynomial interpolating the forward solution
values at $0,\Delta t,2\Delta t,3\Delta t,4\Delta t$.
We choose $m$ sufficiently large that the forward Euler substep
$\delta t=\Delta t/m$ satisfies the required stability restriction.

We also compute a reference solution at the final time $T$ using the
same finite-difference scheme, with sufficiently small spatial and
temporal step sizes $h$ and $\delta t$. We then compare this reference solution with the numerical solutions produced by two threshold dynamics methods: our proposed two-step scheme using the selected kernels, and the original MBO scheme using a single standard Gaussian kernel.

For each computation, the error is measured by the $\ell^2$ difference between the graph produced by the threshold dynamics scheme and the high-resolution finite-difference reference solution at time $T$. The resulting errors and observed convergence orders are reported in Table~\ref{tab:error_f1}.

\begin{table}[h]
\centering
\begin{tabular}{c|c|c|c|c|c}
 $nt$ & $\Delta t$ & Error & Order & Error (original MBO) & Order
\\
\hline
$8$
& $0.0025$
& $0.00036151$
& --
& $0.000819$
& --
\\
\hline
$16$
& $0.00125$
& $8.524 \times 10^{-5}$
& $2.1$
& $0.00041543$
& $1.0$
\\
\hline
$32$
& $0.000625$
& $2.1383 \times 10^{-5}$
& $2.0$
& $0.00020894$
& $1.0$
\\
\hline
$64$
& $0.0003125$
& $5.5138 \times 10^{-6}$
& $2.0$
& $0.00010476$
& $1.0$
\\
\hline
$128$
& $0.00015625$
& $1.4189 \times 10^{-6}$
& $2.0$
& $5.2546\times 10^{-5}$
& $1.0$
\end{tabular}
\caption{Errors and observed convergence orders for the evolution of
$f(x,y)= -\frac{1}{10} \cos(2\pi y)\sin(2\pi x) - \frac{1}{5}\cos(2\pi y) + \frac{1}{2}$ up to time $T=0.02$.}
\label{tab:error_f1}
\end{table}

\noindent

\begin{figure}[h]
    \centering
    \includegraphics[width=0.9\linewidth]{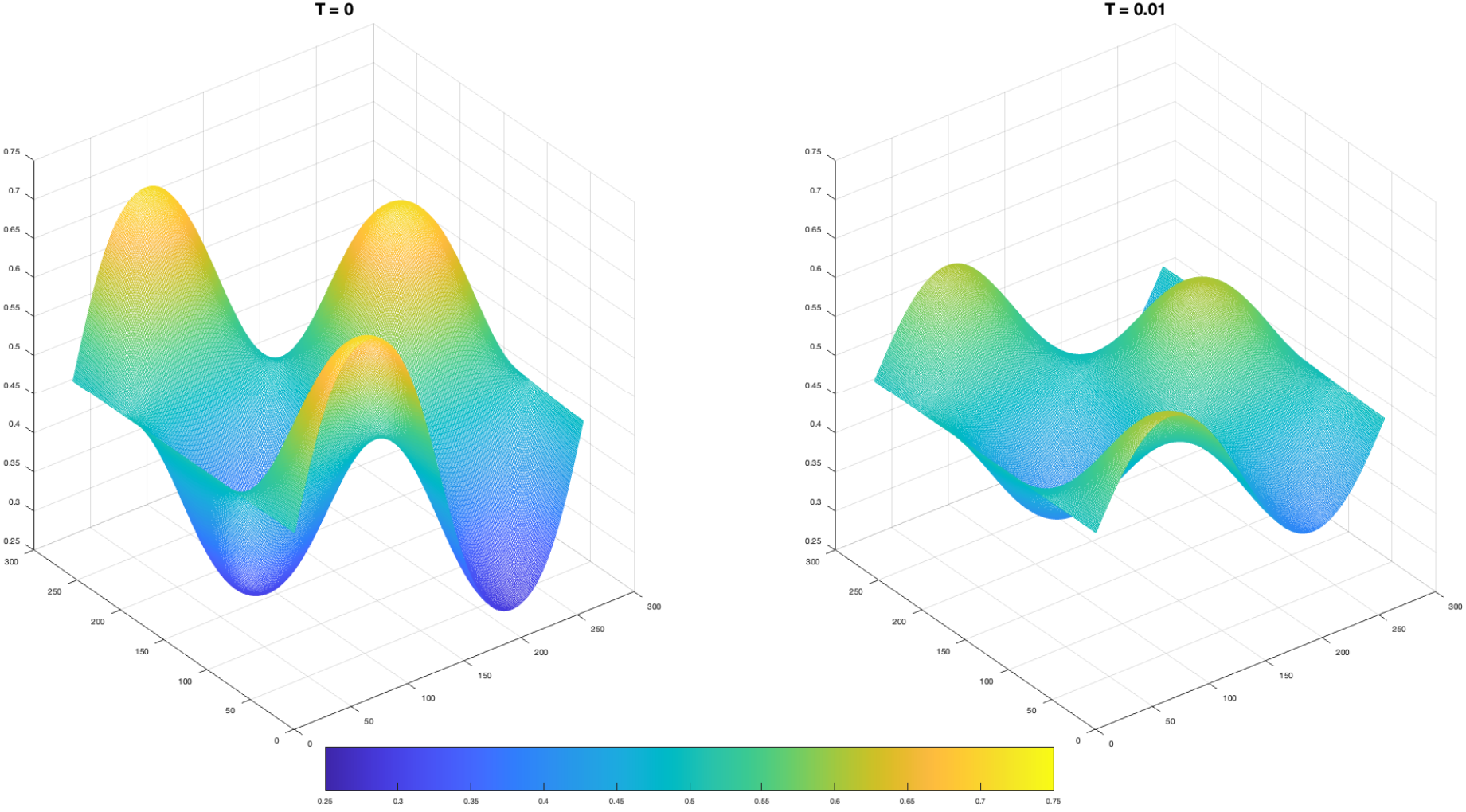}
    \caption{Left: Graph of the function
    $f(x,y) = \frac{1}{4}\sin\Bigl(\cos(2\pi x) \sin(2\pi y)\Bigr) + \frac{1}{2}$.
    Right: The surface evolved by mean curvature flow up to time $T=0.01$.}
    \label{fig:case3}
\end{figure}

Our second experiment for graph is performed in a similar setting, using the graph of the periodic function

\[
f(x,y) = \frac{1}{4}\sin\Bigl(\cos(2\pi x) \sin(2\pi y)\Bigr) + \frac{1}{2}, \qquad (x,y)\in[0,1]^2.
\] See Figure~\ref{fig:case3} for the initial surface and its evolution under mean curvature flow up to time $T=0.01$, and  Table~\ref{tab:error_f3} for the corresponding errors and observed convergence orders.

\begin{table}[h]
\centering
\begin{tabular}{c|c|c|c|c|c}
 $nt$ & $\Delta t$ & Error & Order & Error (original MBO) & Order\\
\hline
$4$
& $0.0025$
& $0.00073653$
& $-$
& $0.00055327$
& $-$
\\
\hline
$8$
& $0.00125$
& $0.00020934$
& $1.8$
& $0.0002891$
& $0.9$
\\
\hline
$16$
& $0.000625$
& $5.4206 \times 10^{-5}$
& $1.9$
& $0.00014759$
& $1.0$
\\
\hline
$32$
& $0.0003125$
& $1.3711 \times 10^{-5}$
& $2.0$
& $7.454\times 10^{-5}$
& $1.0$
\\
\hline
$64$
& $0.00015625$
& $3.4752 \times 10^{-6}$
& $2.0$
& $3.7461 \times 10^{-5}$
& $1.0$
\end{tabular}
\caption{Errors and observed convergence orders for the evolution of
$f(x,y) = \frac{1}{4}\sin\Bigl(\cos(2\pi x) \sin(2\pi y)\Bigr) + \frac{1}{2}$ up to time $T=0.01$.}
\label{tab:error_f3}
\end{table}

\section{Appendix: Some Barriers}
\label{sec:motivation}
This section provides motivation for multi-step versions of (\ref{eq:mbo1}) \& (\ref{eq:mbo2}) studied in this paper: We 
recall from \cite{Selim21} some barriers to high order consistency of the original one-step algorithm, strengthen them, and record some new ones.
These results strongly suggest turning our attention to multi-step and/or multi-stage versions of (\ref{eq:mbo1}) \& (\ref{eq:mbo2}), and favor energy stability over monotonicity, even in two-phase flows.

It was already established in \cite{Selim21} that in dimensions three and higher, no finite linear combination of Gaussians used as the convolution kernel of a standard (one-step, single-stage) MBO scheme can achieve second order consistency in time, even without demanding other desirable properties such as unconditional stability.
Our first task is to restate this negative result in greater generality, establishing non-existence of one-step one-stage MBO schemes of the form (\ref{eq:mbo1}) \& (\ref{eq:mbo2}) that attain second order consistency with mean curvature motion in dimensions $d\geq 3$.
To that end, we begin with a simple lemma on approximation of radially symmetric functions via Gaussians {\em centered} at the origin.


\begin{lemma}
\label{lemma:linear_combination_gaussians}
Let $K\in\mathcal{S}(\mathbb{R}^2)$ be a radially
symmetric convolution kernel. Then there exists a sequence of finite linear
combinations of centered Gaussian kernels
\[
    K_n(x)=\sum_{j=1}^{N_n}c_{j,n}G_{\alpha_{j,n}}(x),
    \qquad
    G_\alpha(x)
    =
    \frac{1}{4\pi\alpha}
    \exp\left(-\frac{|x|^2}{4\alpha}\right),
\]
where $c_{j,n}\in\mathbb{R}$ and $\alpha_{j,n}>0$, such that
\[
    \|K_n-K\|_{m,M}\longrightarrow0
    \qquad\text{for every }m,M\in\mathbb{N}_+,
\]
where
\[
    \|u\|_{m,M}
    :=
    \max_{|\beta|\le m}
    \sup_{x\in\mathbb{R}^2}
    (1+|x|)^M|\partial^\beta u(x)|.
\]
\end{lemma}
\begin{proof}
Fix $m,M\in\mathbb{N}_+$ and $\epsilon>0$.
Since $K\in\mathcal{S}(\mathbb{R}^2)$ is radially symmetric,
we may choose a radial function $F\in C_c^\infty(\mathbb{R}^2)$
such that
\begin{equation}
\label{eq:gaussian_cutoff}
  \|K-F\|_{m,M}
    =
    \max_{|\beta|\le m}
    \sup_{x\in\mathbb{R}^2}
    (1+|x|)^M|\partial^\beta(K-F)(x)|
    <
    \frac{\epsilon}{2}.  
\end{equation}

\noindent Since $F$ is radial, we can write
\[
    F(x)=f(|x|^2),
    \qquad f\in C_c^\infty([0,\infty)).
\]

\noindent Define
\[
    R(s)=
    \begin{cases}
        s^{-1}f(-\log s), & 0<s\le1,\\
        0, & s=0.
    \end{cases}
\]
Since $f$ is compactly supported, $R$ vanishes near $0$, and smoothness of $f$ gives smoothness at $s=1$. Therefore, $R\in C^\infty([0,1])$, 
and
\[
    F(x)=e^{-|x|^2}R(e^{-|x|^2}).
\]

\noindent A simple argument based on the standard Weierstrass approximation theorem ensures that for every $\delta>0$, there exists a polynomial $P$ with
\begin{equation}
    \|R-P\|_{C^m([0,1])}\le\delta,
    \label{eq:polynomial_Cm}
\end{equation}
where the $C^m$ norm is the maximum of the uniform norms of the derivatives through order $m$.
Writing $P(s)=\sum_{j=0}^{N}b_js^j$, define
\[
    Q(x)
    =
    e^{-|x|^2}P(e^{-|x|^2})
    =
    \sum_{j=0}^{N}b_je^{-(j+1)|x|^2}
    =
    \sum_{j=0}^{N}
    \frac{\pi b_j}{j+1}G_{1/(4(j+1))}(x).
\]
Thus $Q(x)$ is a finite centered Gaussian combination.

\noindent Set $s=e^{-|x|^2}$ and $E=R-P$.
Repeated differentiation of $F-Q=sE(s)$ gives
\[
    \partial^\beta(F-Q)(x)
    =
    \sum_{k=0}^{|\beta|}
    p_{\beta,k}(x)s^{k+1}E^{(k)}(s),
\]
where $p_{\beta,k}$ are polynomials depending only on
$\beta$ and $k$, with degree at most $|\beta|$.

\noindent Their coefficients are therefore independent of $R$ and $P$,
and
\[
    \sum_{k=0}^{|\beta|}|p_{\beta,k}(x)|
    \le C_m(1+|x|)^m,
    \qquad |\beta|\le m.
\]
Since $s^{k+1}\le s$ and
$\|E^{(k)}\|_{L^\infty([0,1])}\le\delta$,
\[
    \max_{|\beta|\le m}
    |\partial^\beta(F-Q)(x)|
    \le
    C_m\delta(1+|x|)^m e^{-|x|^2}.
\]
Hence
\[
    \|F-Q\|_{m,M}
    \le
    C_m\delta
    \sup_{r\ge0}(1+r)^{M+m}e^{-r^2}
    =:C_{m,M}\delta.
\]
Choosing $\delta<\varepsilon/(2C_{m,M})$ and using
\eqref{eq:gaussian_cutoff}, we obtain
\[
    \|K-Q\|_{m,M}<\varepsilon.
\]

\noindent More specificallly, choose $K_n$ such that
\[
    \|K-K_n\|_{n,n}<\frac1n.
\]
and for fixed $m,M$ and $n\ge\max\{m,M\}$,
\[
    \|K-K_n\|_{m,M}
    \le\|K-K_n\|_{n,n}<\frac1n.
\]
Thus $K_n\to K$ in $\mathcal{S}(\mathbb{R}^2)$.

\end{proof}

\noindent The proof of Lemma~\ref{lemma:linear_combination_gaussians}
extends to every dimension $d\geq 1$ after adjusting the normalization
constant in $G_\alpha$. Thus, for every radially symmetric
$K\in\mathcal S(\mathbb R^d)$ with $\int_{\mathbb R^d}K=1$, there exist
finite linear combinations of Gaussians
\[
    K_n=\sum_{j=1}^{N_n}c_{j,n}G_{\alpha_{j,n}},
    \qquad
    \int_{\mathbb R^d}K_n=1,
\]
such that $K_n\to K$ in $\mathcal S(\mathbb R^d)$.
Recall that $\theta_K$ is defined for linear combination of Gaussian kernels in~\eqref{eq:formofK}.
Let
\[
    \theta_{K_n}(p)
    =
    \sum_{j=1}^{N_n}c_{j,n}\alpha_{j,n}^{p/2}
\]

\begin{definition}
\label{def:moments}
\noindent Let $d\geq 2$, and let $K\in\mathcal S(\mathbb R^d)$ be
radially symmetric. Writing $x\in\mathbb R^{d-1}$ for the tangential
coordinates and $y\in\mathbb R$ for the normal coordinate, we define
the \textit{radial moments on the tangent hyperplane} by
\[
    m_i(K) := \int_{\mathbb R^{d-1}} |x|^i K(x,0)\,dx,
    \qquad i\in\{0,2,4\}.
\]
\end{definition}

For a radial kernel $K$, the factor $1/m_0(K)$ appears in the normal velocity formula of \cite{ishii_pires_souganidis}; the authors therefore assume that $m_0(K) \not= 0$ for the class of (not necessarily radial) kernels they study.
In \cite{elsey_esedoglu_anisotropy}, the authors explicitly identify this factor as the {\em mobility} associated with $K$ (see also \cite{ejz}). 
Thus $m_0(K)\neq 0$ is a natural assumption on the kernel $K$ of threshold dynamics algorithms, corresponding to {\em finite mobility}.
Below, we will restrict attention only to radial kernels that respect this condition.

By Lemma~\ref{lemma:linear_combination_gaussians}, the Gaussian
combinations $K_n$ converge to $K$ in $\mathcal S(\mathbb R^d)$.
We may therefore pass to the limit in the Gaussian moment identities
to obtain
\begin{align}
    &\theta_{K_n}(-1)
    = 2\sqrt{\pi}\,m_0(K_n)
    \longrightarrow 2\sqrt{\pi}\,m_0(K), \label{eq:identity1}\\
    &\theta_{K_n}(1)
    = \frac{\sqrt{\pi}}{d-1}\,m_2(K_n)
    \longrightarrow \frac{\sqrt{\pi}}{d-1}\,m_2(K),\label{eq:identity2}\\
     &\theta_{K_n}(3)
    = \frac{\sqrt{\pi}}{2(d-1)(d+1)}\,m_4(K_n)
    \longrightarrow \frac{\sqrt{\pi}}{2(d-1)(d+1)}\,m_4(K),\label{eq:identity3}\\
     &\theta_{K_n}(-3)
    = -4\sqrt{\pi}\int_{\mathbb R^{d-1}}\partial_{yy}K_n(x,0)\,dx
    \longrightarrow
    -4\sqrt{\pi}\int_{\mathbb R^{d-1}}\partial_{yy}K(x,0)\,dx \label{eq:identity4}.
\end{align}
These limits depend only on $K$ and thus define $\theta_K(p)$
for $p\in\{-3,-1,1,3\}$.

We can now state a much more general version of the obstruction to second order accurate one-step MBO schemes of the form (\ref{eq:mbo1}) \& (\ref{eq:mbo2}) in dimensions three and higher that was originally recognized in \cite{Selim21}.

\begin{claim}
    \label{barrier1}
    Let $K\in \mathcal{S}(\mathbb{R}^3)$ be radially symmetric, with no assumptions on positivity. Moreover, assume that
    \begin{equation}
    \label{eq:condition_on_K}
    m_0(K)  \neq 0.
    \end{equation}
    Then the one-step threshold dynamics scheme (\ref{eq:mbo1}) \& (\ref{eq:mbo2}) with $K$ as its convolution kernel cannot be second-order consistent with motion by a normal interfacial speed of the form $v_n=c H$  regardless of the constant $c>0$. 
\end{claim}

\begin{proof}
Suppose the scheme with radially symmetric Schwarz kernel $K$ is second-order consistent with $v_n=cH$ for some fixed $c>0$.
By Lemma \ref{lemma:linear_combination_gaussians}, there exist finite linear combinations of centered Gaussians $K_n \rightarrow K$ .\\

\noindent Suppose that the interface is locally given by the graph of a smooth function $g$ satisfying $g(0)=0$ and $\nabla g(0)=0$. Following the consistency calculation in~\cite{Selim21}, the threshold height $z_h$
after one step of the standard MBO scheme has the expansion
\[
    z_h
    = h B_1 H
    + h^2\bigl(B_2\Delta^2 g + B_3 H^3 + B_4 H\kappa\bigr)
    + O(h^3),
\]
where $H$, $\kappa$, and $\Delta^2 g$ are evaluated at the origin.\\

For a finite linear combination $K_n$ of centered Gaussians, the
coefficients satisfy
\[
\begin{aligned}
    B_1(K_n)
    &= \frac{\theta_{K_n}(1)}{\theta_{K_n}(-1)},\\
    B_2(K_n)
    &= \frac{\theta_{K_n}(3)}{2\theta_{K_n}(-1)},\\
    B_4(K_n)
    &= \frac{3\theta_{K_n}(3)}{\theta_{K_n}(-1)}
       - \left(\frac{\theta_{K_n}(1)}{\theta_{K_n}(-1)}\right)^2.
\end{aligned}
\]

Lemma~\ref{lemma:linear_combination_gaussians} then extends these coefficient formulas to every radial Schwartz kernel, Since the limiting denominator is nonzero, we may pass to the limit to obtain, writing $m_i=m_i(K)$, and by equations (\ref{eq:identity1})--(\ref{eq:identity4})
\begin{align}
\label{eq:consistency3d}
    B_1=\frac{m_2}{4m_0},\qquad 
    B_2=\frac{m_4}{64m_0},\qquad
    B_4=\frac{3m_4}{32m_0}-\frac{m_2^2}{16m_0^2}.
\end{align}

Comparing the coefficients of $H$, $\Delta^2 g$, and $H\kappa$ with those in the exact expansion~\eqref{eq:exacttaylor3d} for $v_n=cH$
gives the necessary conditions
\[
    B_1=c,\qquad B_2=\frac{c^2}{2},\qquad B_4=3c^2.
\]
However, substituting the first two conditions into the identity
$B_4=6B_2-B_1^2$ from~\eqref{eq:consistency3d} yields
\[
    B_4=6\cdot\frac{c^2}{2}-c^2=2c^2.
\]
Since $c>0$, this contradicts the required value $B_4=3c^2$.
\end{proof}

Next, we turn to dimension $d=2$. Claim \ref{barrier2} below answers in the negative a question that originally came up in \cite{Selim21}: While in dimension $d=2$ there is a monotone MBO scheme that is second order consistent with curve shortening flow as was exhibited in that paper, it is not possible to further demand the Fourier transform of the kernel to be nonnegative in the interest of also establishing also an energy stability property.

\begin{claim}
\label{barrier2}
    In a one-step one-stage MBO scheme with a single kernel for mean curvature flow in 2D, there is no radially symmetric, unit mass kernel $K\in\mathcal{S}(\mathbb{R}^2)$ that satisfies all of the following three properties simultaneously:
    \begin{enumerate}
        \item The scheme with the kernel in the convolution step is second-order consistent in time with a normal speed of the form $v_n = cH$, $c>0$ a constant;
        \item The kernel is positive in physical space;
        \item The kernel has a positive Fourier transform.
    \end{enumerate}
\end{claim}

\begin{proof}
We use Lemma~\ref{lemma:linear_combination_gaussians}, which approximates any radial Schwartz kernel by finite linear combinations of centered Gaussian kernels, and then we pass the consistency expansion for Gaussian combinations to the limiting kernel. Second-order consistency then imposes identities that are incompatible with simultaneous nonnegativity of $K$ and $\widehat K$.

Assume for contradiction, that a radially symmetric kernel $K\in\mathcal{S}(\mathbb{R}^2)$ satisfies
all three properties, with $\int_{\mathbb{R}^2}K=1$. \\

In dimension two, we adopt the notation
\[
m_{-2}(K) := -4\sqrt{\pi}\int_{\mathbb R}\partial_{yy}K(x,0)\,dx,
\qquad\text{so that}\qquad
\theta_{K_n}(-3) \rightarrow m_{-2}(K).
\]
In \cite{Selim21}, the second-order consistency of the scheme with kernel $K_n$ requires
\begin{enumerate}
    \item
    \[
        \frac{\theta_{K_n}(1)^2}{\theta_{K_n}(-1)^2}
        =
        \frac{\theta_{K_n}(3)}{\theta_{K_n}(-1)}.
    \]

    \item
    \[
        \frac{\theta_{K_n}(3)}{\theta_{K_n}(-1)}
        =
        -\frac{\theta_{K_n}(1)^3\theta_{K_n}(-3)
            +
            6\theta_{K_n}(1)^2\theta_{K_n}(-1)^2
            -
            15\theta_{K_n}(-1)^3\theta_{K_n}(3)}
            {12\theta_{K_n}(-1)^4}.
    \]
\end{enumerate}
Combining these identities yields
\[
\theta_{K_n}(-3)= -\frac{3\theta_{K_n}(-1)^2}{\theta_{K_n}(1)} <0.
\]

Passing to the limit $K_n\to K$ and consider dimension two in equations (\ref{eq:identity1})-(\ref{eq:identity4}), we have
\[
    \theta_K(-1)=2\sqrt{\pi}\,m_0(K),\qquad
    \theta_K(1)=\sqrt{\pi}\,m_2(K),\qquad
    \theta_K(3)=\frac{\sqrt{\pi}}{6}\,m_4(K).
\]
The two consistency conditions therefore become
\[
    m_0(K)m_4(K)=3m_2(K)^2,
    \qquad
    m_{-2}(K)=-12\sqrt{\pi}\,\frac{m_0(K)^2}{m_2(K)}.
\]
Since $K$ is radial, nonnegative, and normalized, both $m_0(K)$
and $m_2(K)$ are positive. Hence $m_{-2}(K)<0$.\\

On the other hand, consider $T(y) = \int_{\mathbb{R}} K(x,y)dx$, and then 
\[
\widehat{T}(\eta) = \int_{\mathbb{R}}\int_{\mathbb{R}} K(x,y)e^{-iy\eta} \; dy\;dx = \widehat{K}(0,\eta)
\]

Fourier inversion gives
\[
    T(y)=\frac{1}{2\pi}\int_{\mathbb R}
    \widehat K(0,\eta)e^{i\eta y}\,d\eta.
\]

Differentiating twice at $y=0$ and using the definition of $m_{-2}(K)$,
we obtain
\[
    m_{-2}(K)
    =-4\sqrt{\pi}\,T''(0)
    =\frac{2}{\sqrt{\pi}}\int_{\mathbb R}
      \eta^2\widehat K(0,\eta)\,d\eta
    \geq 0,
\]
since $\widehat K\geq 0$. This contradicts the consistency condition
\[
    m_{-2}(K)
    =-12\sqrt{\pi}\,\frac{m_0(K)^2}{m_2(K)}<0.
\]

\end{proof}

Together, these findings motivate the development of multistep or multistage schemes to achieve higher-order consistency while retaining energy-based stability, particularly for mean curvature motion in three dimensions.
\medskip

\noindent \textbf{Acknowledgement. } Jiajia Guo and Selim Esedo\=glu gratefully acknowledge support from NSF DMS-2410272.\\

\noindent 
\textbf{Disclosure on AI Use.}
The authors used ChatGPT-6 Astra to assist with revising the exposition and improving the code used to implement the algorithms. The authors take full responsibility for the final manuscript, including the mathematical arguments and numerical results.

\bibliographystyle{plain}
\bibliography{main}

\end{document}